\documentclass[11pt,reqno]{amsart}
\usepackage[T1]{fontenc}
\usepackage{lmodern,amssymb,mathtools,microtype}
\usepackage[letterpaper,textwidth=6.06in,textheight=8.9in,headsep=18pt,footskip=25pt]{geometry}
\usepackage{enumitem,needspace}
\usepackage[dvipsnames]{xcolor}
\definecolor{ink}{RGB}{18,58,84}
\usepackage[colorlinks=true,linkcolor=ink,citecolor=ink,urlcolor=ink,bookmarksnumbered=true]{hyperref}
\hypersetup{pdftitle={Jacobian pairs with restricted supports and the first layer below a Newton edge},pdfauthor={Thuy Nguyen}}
\allowdisplaybreaks[1]
\setlist[enumerate]{label=\textup{(\roman*)},leftmargin=2.3em,itemsep=2pt,topsep=4pt}
\newtheorem{theorem}{Theorem}[section]
\newtheorem{mainthm}{Theorem}

\newtheorem{lemma}[theorem]{Lemma}
\newtheorem{prop}[theorem]{Proposition}
\newtheorem{cor}[theorem]{Corollary}
\theoremstyle{definition}
\newtheorem{example}[theorem]{Example}
\newtheorem{remark}[theorem]{Remark}

\numberwithin{equation}{section}
\newcommand{\C}{\mathbb C}
\newcommand{\Z}{\mathbb Z}

\newcommand{\cs}{\mathbb C^\times}
\newcommand{\Supp}{\operatorname{Supp}}
\newcommand{\Conv}{\operatorname{Conv}}

\newcommand{\ord}{\operatorname{ord}}
\newcommand{\wt}{\operatorname{wt}}
\newcommand{\SpecD}{\mathcal D}
\newcommand{\fl}[1]{\left\lfloor #1\right\rfloor}
\newcommand{\cl}[1]{\left\lceil #1\right\rceil}
\newcommand{\init}{\operatorname{in}}
\newcommand{\lc}{\operatorname{lc}}
\newcommand{\arx}[1]{\href{https://arxiv.org/abs/#1}{arXiv:#1}}
\newcommand{\doi}[1]{\href{https://doi.org/#1}{doi:\nolinkurl{#1}}}
\title[Jacobian pairs with restricted supports]{Jacobian pairs with restricted supports\\
and the first layer below a Newton edge}
\author{Thuy Nguyen}
\address{S\~ao Paulo State University (UNESP), Brazil}
\date{}
\begin{document}

\begin{abstract}
A complex plane Jacobian pair is a polynomial automorphism if
both supports lie on the boundaries of their Newton polygons.
For a triangular polygon it suffices to exclude mixed monomials
from the first occupied layer below the oblique edge of one
component. We classify these components and determine their mates.
For degrees $m,n>1$ let $d=\gcd(m,n)$. The two highest occupied
degrees of either component differ by at most $d-1$. Equality for
one component forces equality for both. We show that these pairs
are precisely the automorphisms of the form $(U,\gamma X+R(U))$
with $U=cX^d+uY+vX+\beta$, $cu\gamma\ne0$ and $\deg R\ge1$,
up to a linear change of variables and reordering the pair. We also obtain a
stronger bound for two distinct leading factors and a weighted
criterion. Our estimates on adjacent Newton edges give lower
bounds for the number of occupied interior points on a single
layer of a hypothetical counterexample. Finally we determine the
degrees attainable by linear cancellation with fixed full supports
and fixed linear parts in plane automorphisms.
\end{abstract}
\maketitle

\section{Introduction}\label{sec:intro}

A pair $(f,g)$ in $\C[x,y]$ is a \emph{Jacobian pair} if
\[
 J(f,g)=f_xg_y-f_yg_x\in\cs.
\]
We call $g$ a \emph{Jacobian mate} of $f$. Unless otherwise
specified, $(f,g)$ denotes a Jacobian pair in $\C[x,y]$.
The two-dimensional complex Jacobian conjecture asks whether every
such pair satisfies $\C[f,g]=\C[x,y]$. A \emph{counterexample}
is a Jacobian pair for which this equality fails.

For $h=\sum c_{ij}x^iy^j$ put
\[
 \Supp(h)=\{(i,j):c_{ij}\ne0\},\qquad
 N(h)=\Conv\bigl(\Supp(h)\cup\{(0,0)\}\bigr).
\]
A lattice point is \emph{occupied} if it belongs to the support.
A monomial is \emph{mixed} if both exponents are positive.
Including the origin in $N(h)$ makes the polygon independent of
the constant term. We use $\deg 0=-\infty$.

Abhyankar's polygon criterion relates the plane conjecture to the
shape of the Newton polygons of all polynomials admitting a mate
\cite{Abhyankar,Lang}. A linear change makes both polygons of any
given pair triangles (Proposition~\ref{prop:generic}), but can
change the distribution of their occupied points. Which restrictions
on the supports in the given coordinates force invertibility?

\subsection*{Boundary supports and the first layer}
The first result allows arbitrary polygons.

\begin{mainthm}[Two boundary supports]\label{thm:both}
If $(f,g)$ is a Jacobian pair and
\[
 \Supp(f)\subseteq\partial N(f),\qquad
 \Supp(g)\subseteq\partial N(g),
\]
then $\C[f,g]=\C[x,y]$.
\end{mainthm}

The hypothesis concerns the absence of occupied interior points.
It allows arbitrary gaps among the occupied points on the boundary.
The proof uses different information in two geometric cases.
At an edge of negative slope, we show that a counterexample with
one boundary support would force multiplicity two for each non-axis
factor of the edge polynomial. Comparing the two components then
settles this case. In the absence of such an edge, the boundary
condition restricts the first two columns of positive $x$-exponent.
The constant and linear coefficients in $x$ of $J(f,g)$ then give
incompatible conditions on $f_y(0,0)$ (Lemma~\ref{lem:axisjet}).

When one polygon is triangular, we can dispense with every support
condition on the other component. For $k,b\in\Z_{>0}$ put
\[
 T_{k,b}=\Conv\{(0,0),(kb,0),(0,b)\},\qquad \Delta_b=T_{1,b}.
\]
Every triangular Newton polygon of a polynomial admitting a mate has
this form after possibly interchanging $x$ and $y$
(Section~\ref{sec:edge}). Whenever we use $k,b$ for such a polygon,
we make this interchange first.

For $N(f)=T_{k,b}$ write $f=\sum f_{[j]}$, where $f_{[j]}$ consists of
the terms of weight $j$ for $\wt(x)=1$, $\wt(y)=k$. The oblique edge
carries $f_{[kb]}$. When $b\ge2$, define
\begin{equation}\label{eq:layer}
 s=\max\{j:0<j<kb,\ f_{[j]}\ne0\},\qquad
 \ell=kb-s.
\end{equation}
The linear part of $f$ is nonzero, so $s$ exists. We call $f_{[s]}$
the \emph{first layer below the edge} and $\ell$ the \emph{gap}.
The index $s$ is determined by the support and may be strictly less
than $kb-1$.

\begin{mainthm}[A criterion on one component]\label{thm:main}
Let $(f,g)$ be a Jacobian pair with $N(f)=T_{k,b}$, $b\ge2$.
The following conditions are equivalent.
\begin{enumerate}
\item The first layer $f_{[s]}$ has no mixed monomial.
\item $\Supp(f)\subseteq\partial N(f)$.
\item The polynomial $f$ has one of the following forms, according
to the value of $k$.
\begin{align*}
 k=1:\quad &f=cL^b+A+\beta,\qquad L=ux+vy,\quad uv\ne0,\quad J(L,A)\ne0,\\
 k>1:\quad &f=cL^b+eL+ax+\beta,\qquad L=y+\alpha x^k,\quad \alpha a\ne0.
\end{align*}
Here $A$ is a linear form, $c\in\cs$ and $e,\beta\in\C$.
\end{enumerate}
In both cases every mate is of the form
\[
                     g=\gamma L+R(f),\qquad
                     \gamma\in\cs,\quad R\in\C[T].
\]
In particular, $\C[f,g]=\C[x,y]$. For $b=1$ invertibility always
holds, with $f=ay+P(x)$ and $g=\gamma x+R(f)$, $a\gamma\ne0$.
\end{mainthm}

Thus a condition on a single layer forces every lower mixed
coefficient to vanish. There is no degree restriction on the mate,
even when it has occupied interior points. For instance, let $L=y+x^3$, $f=L^4+x$ and
$g=L+f^r$ with $r\ge2$. The support of $f$ lies on the boundary of
$T_{3,4}$. The term $rxL^{4(r-1)}$ of $g$ contributes interior points
to $T_{3,4r}$. The inverse starts with $L=g-f^r$ and $x=f-L^4$.

\Needspace{22\baselineskip}
\subsection*{Classification at the extremal gap}
For a nonlinear component $h=\sum_j h_j$ in ordinary homogeneous
parts, write
\[
 \ell_h=\deg h-\max\{j<\deg h:h_j\ne0\}.
\]
The linear part of $h$ is nonzero. Thus $\ell_h$ measures the
gap between its two highest occupied degrees. An extremal gap in
either component determines the form of the entire pair.

\begin{mainthm}[Extremal gap criterion and classification]\label{thm:extremal}
Let $(f,g)$ be a Jacobian pair of degrees $m,n>1$ and put
$d=\gcd(m,n)$. Then $1\le\ell_f,\ell_g\le d-1$.
The following conditions are equivalent.
\begin{enumerate}
\item At least one of $\ell_f,\ell_g$ equals $d-1$.
\item $\ell_f=\ell_g=d-1$.
\item In suitable linear coordinates $X,Y$ on the source and
after possibly interchanging the components, the pair is
\[
 U=cX^d+uY+vX+\beta,\qquad V=\gamma X+R(U),
\]
where $c,u,\gamma\in\cs$, $v,\beta\in\C$ and $R\in\C[T]$ is
nonconstant.
\end{enumerate}
Under these equivalent conditions $\C[f,g]=\C[x,y]$,
$\min(m,n)=d$ and the two leading forms are scalar multiples
of powers of the same linear form.
\end{mainthm}

Thus every counterexample satisfies $\ell_f,\ell_g\le d-2$.
The criterion applies to arbitrary Newton polygons and requires
only the two highest occupied degrees of one component and the
degree of its mate. Corollary~\ref{cor:tiltedextreme} gives a
weighted invertibility criterion under the hypotheses of
Proposition~\ref{prop:tilted}. Example~\ref{ex:sharp} attains
both gap bounds.

Theorems~\ref{thm:both}, \ref{thm:main} and~\ref{thm:extremal}
all use Lemma~\ref{lem:turn}. We vary the weight until a second
point meets the supporting line at an endpoint of a face.
Two successive exponents on the new face constrain every point
of the support in the original grading. For instance, if $r=m/d$
and $f_m=cH^r$ with $H$ the common degree-$d$ form given by
similarity, then $H^{r-1}\mid f_{m-\ell_f}$
(Theorem~\ref{thm:ordinary}). If $H$ has two distinct factors of
multiplicities $a<b$, Proposition~\ref{prop:twofactor} gives
\[
 \ell_f,\ell_g\le\fl{\frac{(d-1)(b-a)}{b}}.
\]
If $H$ has just one distinct factor, equality in the original
bound forces a component of degree $d$ to be linear in a
complementary variable with constant leading coefficient.

\subsection*{Counting occupied interior points}
For $N(f)=T_{k,b}$ with $b\ge2$ and $s$ as in \eqref{eq:layer}, let
\[
 I_k(f)=\#\{(i,j)\in\Supp(f):i,j>0,\ i+kj=s\}.
\]
This counts the occupied interior points in the first layer.

\begin{mainthm}[Interior points]\label{thm:interior}
Suppose $(f,g)$ is a counterexample and $N(f)=T_{k,b}$. Then
$b\ge32$ and
\[
 I_k(f)\ \ge \begin{cases}
 \fl{b/4},& k=1,\\[2pt]
 \cl{b/2}-1,& k>1.
 \end{cases}
\]
The same conclusions hold for either component in any coordinates
in which its Newton polygon is triangular.
\end{mainthm}

The first layer must contain at least eight interior points for
$k=1$ and fifteen for $k>1$. These thresholds use Heitmann's
gcd bound \cite{Heitmann} via \cite[Corollary~6.6]{VGG}.
Theorems~\ref{thm:both}, \ref{thm:main} and~\ref{thm:extremal}
are independent of this arithmetic bound.

How far below the top edge can these points lie? Suppose that
$(f,g)$ is a counterexample with $N(f)=\Delta_m$, and let $s$ be
the second highest occupied degree of $f$. In
Corollary~\ref{cor:position} we combine Theorems~\ref{thm:extremal}
and~\ref{thm:interior} to obtain
\[
             s\ge\cl{m/2}+2,\qquad I_1(f)\ge\fl{m/4}.
\]
Thus the degree of $f$ alone bounds both the position of the first
occupied layer below the edge and the number of mixed monomials on
that \emph{same} layer. For instance, if $m=160$, the homogeneous
component $f_s$ must contain at least $40$ mixed monomials, with
$s\ge82$. By Proposition~\ref{prop:generic}, a single linear change
of variables makes both Newton polygons standard triangles. In
these coordinates the two bounds apply to both components
simultaneously.

\Needspace{5\baselineskip}
For $k=1$ the stronger estimate $I_1(f)\ge\cl{b/2}-1$ holds if
the leading form has one distinct linear factor. If it has two,
we obtain the same estimate outside a finite set of ratios of
the two roots of $f_b(1,z)$ (Corollary~\ref{cor:prescribed}).
This restriction concerns the given coordinates. In particular,
the estimate holds whenever the ratio is positive real.

\Needspace{17\baselineskip}
\subsection*{What the support leaves undetermined}
For a Jacobian pair define
\[
 \SpecD(f,g)=\{\deg(\lambda f+\mu g):
                   (\lambda,\mu)\in\C^2\setminus\{(0,0)\}\}.
\]
No such combination is constant. When both degrees are $D>1$,
there is a unique projective direction in which the degree drops.
For an automorphism, the classical bidegree theorem
\cite{vdK,Karas} implies that the smaller degree must divide $D$.
Our last result realizes all these possibilities with the same
two supports, the same two linear parts and Jacobian determinant one.

\begin{mainthm}[Fixed supports and linear parts]\label{thm:fixed}
Fix $D\ge2$. For every positive proper divisor $r$ of $D$ there
is a polynomial automorphism $(f_r,g_r)$ with $J(f_r,g_r)=1$,
linear part $(2x+3y,x+2y)$ and
\[
 \Supp(f_r)=\Supp(g_r)=
 \{(i,j)\in\Z_{\ge0}^2:1\le i+j\le D\},\qquad
 \SpecD(f_r,g_r)=\{r,D\}.
\]
These are all the sets of degrees possible for polynomial
automorphisms with both component degrees equal to $D$.
\end{mainthm}

\subsection*{Relation to earlier work}
We use the classical similarity theorem for Jacobian pairs
as recalled by Nowicki \cite[Theorems~0.1 and~0.2]{Nowicki} and discussed by
Lang \cite{Lang}, together with the
description of edges of negative slope by McKay and Wang
\cite[Theorem~1]{MW}. Similarity compares the two polygons and gives
a common power representation on corresponding faces. The question
addressed here is how these powers constrain the terms
\emph{below} a face, including those separated from it by several
empty layers.

There are two related divisibility results. In their study of
polynomials with a Poisson bracket of small degree, Holik and
Kara\'s \cite[Theorems~5.5 and~5.8]{HK} obtain powers dividing the
component immediately below the highest degree, under hypotheses
on the degrees and on a common linear or square-free form.
For plane Jacobian pairs, our bound \eqref{eq:layers} takes account
of the actual gap and the multiplicity of each factor, even when
the common form has repeated factors.

A second comparison comes from Magnus' formula \cite{Magnus}.
For a reduced degree ratio $2:(2j+1)$, Hurst, Lee, Li and Nasr
\cite[Definition~1.2 and Proposition~2.4 of the preprint]{HLLN}
prove a Laurent divisibility statement for a lower component
of $F-P^2$ under their \emph{generic boundaries} hypothesis.
Taking $P$ homogeneous gives a formal analogue of the first-layer
divisibility in Theorem~\ref{thm:ordinary} when $r=2$.

The distinction between the hypotheses matters even for a
standard triangle. In the convention of \cite{HLLN}, the Newton
polygon of a linear form involving both variables is a primitive
segment. Their genericity condition in direction $(1,1)$ would
therefore exclude every repeated factor of $H$ in this case,
since neither axis divides the top form. By the two-factor
theorem of McKay and Wang \cite[Theorem~1]{MW}, this would force
$\deg H=1$, contrary to \eqref{eq:div} for a nonlinear Jacobian
pair. Our proof works directly in $\C[x,y]$ for arbitrary reduced
ratios and includes repeated factors and factors on the axes.
The support condition in Theorem~\ref{thm:both} concerns the
vanishing of interior coefficients.

For the bound involving $b-a$ we use the auxiliary polynomial of
Valqui, Guccione and Guccione \cite[Theorem~2.6]{VGG}. Related
equations on a face occur in Makar-Limanov
\cite[pp.~303--305]{ML}. In Proposition~\ref{prop:twofactor}
we use Newton's identities to turn a gap in the exponents on
the adjacent face into a lower bound on the number of distinct
nonzero roots. The degree of the auxiliary polynomial after
specialization bounds this number from above. The comparison
controls the gap in the original total degree.

Coefficient comparisons along an axis occur, for example, in
Makar-Limanov's study of reduced Newton polygons
\cite[proof of Theorem~1]{ML}. In Lemma~\ref{lem:axisjet} the
restriction on both supports determines the possible exponents
in two successive columns. This allows us to use the equation
$J(f,g)=\mathrm{const}$ through first order along the axis without
prescribing a ratio of partial degrees.

For the count with two prescribed factors we use a generalized
confluent Vandermonde determinant. Its relation to Schur polynomials
is given by the bialternant formula of Gonz\'alez-Serrano and
Maximenko \cite{GSM}. We give an elementary proof of the counting
statement and use it on the first occupied layer.

The cases of supports on the axes and of powers of linear forms
originate in the author's master's thesis
\cite[Section~5, pp.~47--49]{Thesis}. We give revised statements
and proofs. The elementary criteria in Section~\ref{sec:linear}
and the constructions in Section~\ref{sec:spectrum} grew out of
Section~2.9 and Exercises~2.84--2.86 of the author's book manuscript
\cite{Book}. The proofs here are independent of that manuscript.

\Needspace{14\baselineskip}
\section{Linear changes and elementary criteria}\label{sec:linear}

\begin{prop}[Simultaneous triangles]\label{prop:generic}
For a finite family of nonconstant polynomials $h_i$ of degrees
$d_i$, a single $T\in\mathrm{SL}_2(\C)$ gives
$N(h_i\circ T^{-1})=\Delta_{d_i}$ for every $i$.
No fixed $T$ works for all nonzero linear forms.
\end{prop}
\begin{proof}
Choose two distinct points of $\mathbb P^1$ outside the zero sets
of all the highest homogeneous parts. Take representatives $v_1,v_2$
and rescale the second so that $\det(v_1,v_2)=1$. Use these columns
for $T^{-1}$. Evaluation at the two columns gives the nonzero
coefficients of the two pure powers of degree $d_i$. The degree
bound and the origin give the claimed triangle. Conversely, for a
fixed $T$ let $h=\pi_1\circ T$, where $\pi_1$ is projection onto the
first coordinate. Then $h\circ T^{-1}=x$ has a segment as its
Newton polygon.
\end{proof}

Thus proving invertibility for all pairs with two triangular
polygons would prove the plane conjecture. Indeed, the source
change preserves the Jacobian determinant and can be undone.
It need not preserve the condition on the first layer.

\begin{lemma}[Mates of a coordinate]\label{lem:mate}
If $(f,h)$ is a polynomial automorphism, all Jacobian mates of $f$
are $g=\gamma h+R(f)$ with $\gamma\in\cs$. If some nonzero
linear combination of a Jacobian pair has degree one, the pair is a
polynomial automorphism.
\end{lemma}
\begin{proof}
Write $g=G(f,h)$. Then $J(f,g)=G_2(f,h)J(f,h)$, where $G_2$
is the derivative with respect to the second variable. Substitution
of $(f,h)$ is an isomorphism, so $G_2$ is a nonzero constant.
Integration gives $G(U,V)=\gamma V+R(U)$. Conversely each such
polynomial with $\gamma\ne0$ gives a mate. For the second assertion complete the linear
combination to a target change. In affine source coordinates its
first component is $u$, and the second is $cv+P(u)$ with $c\ne0$
by the same derivative calculation. On the line $u=t$ the inverse
recovers $v$ by subtracting $P(t)$ and dividing by $c$.
\end{proof}

\Needspace{9\baselineskip}
\begin{prop}[Supports on the axes]\label{prop:axes}
Let $(f,g)$ be a Jacobian pair. If $\Supp(f)$ lies on the
coordinate axes, then, interchanging
$x,y$ if necessary,
\[
 f=ay+P(x),\qquad g=bx+R(f),\qquad ab\ne0.
\]
For $\deg f>1$, both supports lie on the axes if and only if $R$
is affine, equivalently if and only if $1\in\SpecD(f,g)$.
In particular, when both supports lie on the axes a linear
combination of degree one always exists.
\end{prop}
\begin{proof}
Write $f=P(x)+Q(y)$. The gradient never vanishes. If neither
derivative were a nonzero constant, each would have a zero, allowing
also the identically zero derivative. This gives a critical point.
After a possible interchange, $Q'=a\ne0$. Now $(f,x)$ is invertible
and Lemma~\ref{lem:mate} applies. For $\deg f>1$ we have
$P'\ne0$. The absence of mixed terms in $g$ is equivalent to
$g_{xy}=aP'(x)R''(f)=0$, hence to $R''=0$.
In that case subtraction gives a linear polynomial. Otherwise
$\deg g=(\deg R)\deg f>\deg f>1$ and no leading terms can cancel.
\end{proof}

\begin{prop}[Linear combinations of degree one]\label{prop:linear}
For a Jacobian pair the following conditions are equivalent.
\begin{enumerate}
\item $f=A+P(L)+\alpha$ and $g=B+Q(M)+\beta$ for linear forms
$A,B,L,M$, constants $\alpha,\beta$ and $P,Q\in T^2\C[T]$.
\item $1\in\SpecD(f,g)$.
\item The representation in \textup{(i)} is possible with $M=L\ne0$.
\end{enumerate}
If both nonlinear parts in \textup{(i)} are nonzero, then
$M=\rho L$ for some $\rho\in\cs$. Writing $L=\lambda A+\mu B$,
one has $\lambda\mu\ne0$ and
\begin{equation}\label{eq:cancellation}
 \lambda P(T)+\mu Q(\rho T)=0,\qquad
 \lambda f+\mu g=L+\lambda\alpha+\mu\beta.
\end{equation}
\end{prop}
\begin{proof}
In (i), $J(A,B)=J(f,g)(0,0)\ne0$. If one nonlinear part vanishes,
(ii) follows. Otherwise, if $J(L,M)\ne0$, the term $P'(L)Q'(M)J(L,M)$
has degree $(\deg P-1)+(\deg Q-1)$, strictly larger than that of
every other term in the determinant. This contradicts constancy.
Hence $J(L,M)=0$.
Set $M=\rho L$. Computing in $A,B$ coordinates gives
\[
 1=J(f,g)/J(A,B)=1+\lambda P'(L)+\mu\rho Q'(\rho L).
\]
Integration yields \eqref{eq:cancellation}, since both constant
terms vanish. Neither scalar can vanish alone.
Conversely, complete a combination $L+c$ of degree one to a target
change. In coordinates $L,L'$ the second component is $aL'+R(L)$
with $a\ne0$ by Lemma~\ref{lem:mate}. Undoing the target change
expresses both nonlinear parts as polynomials in $L$. This proves
(iii), which implies (i).
\end{proof}

For $P=T^m$, $Q=T^n$, $m,n\ge2$, either a component is affine or
$m=n$ and $g-\rho^m f$ has degree one. Related results for homogeneous
nonlinear parts appear in \cite{Zhang,DeFranco}. Lee
\cite[Theorem~2]{Lee} treats a restriction on pairwise sums of
the occupied degrees. Proposition~\ref{prop:linear} allows arbitrary
exponents in $P,Q$ and identifies the cancelling combination.
For instance $(x+y^2,x+y+y^2)$ admits the combination $g-f=y$,
whereas $(x+y^2,y+(x+y^2)^2)$ requires the subtraction $g-f^2=y$.

\section{Powers on adjacent edges and lower components}\label{sec:edge}

For a weight $w=(u,v)$ let $d_w(h)=\max_{(i,j)\in\Supp(h)}(ui+vj)$
and write $\init_w h$ for the sum of the terms attaining the maximum.
For weights with a negative entry we will use this notation only
when the maximum is nonnegative. The next lemma records the
similarity argument in a form that permits one weight to pass
through zero. See \cite{Lang,Nowicki} for the classical results.

\begin{lemma}[The exponent on a face]\label{lem:power}
Let $(P,Q)$ be a Jacobian pair, both of ordinary degree greater
than one, in coordinates $X,Y$. Write
$\deg P:\deg Q=r:t$ in lowest terms. Each support meets both
axes away from the origin. For $w=(u,1)$ with $u\in\mathbb Q$,
\[
 d_w(P):d_w(Q)=r:t,\qquad
 \init_w P=cH^r,\quad \init_w Q=c'H^t
\]
for some $c,c'\in\cs$ and a polynomial $H$ depending on $w$.
The analogous statement holds with the variables interchanged.
\end{lemma}
\begin{proof}
Suppose that $P(0,Y)$ is constant. The polynomial $P$ must depend
on $Y$, since a univariate polynomial with a mate is linear.
Put $u=-\max\{j/i:(i,j)\in\Supp(P),\ i>0\}<0$. Then
$d_w(P)=0$ and $U=\init_w P$ is nonconstant. The invertible
linear part at the origin forces a $Y$ term in $Q$, so
$D=d_w(Q)\ge1$. With $V=\init_w Q$, the part of the Jacobian
of weight $D-u-1>0$ is $J(U,V)$ and must vanish. The weighted
Euler field $E=uX\partial_X+Y\partial_Y$ satisfies $EU=0$ and
$EV=DV\ne0$. But $dU\ne0$, so $J(U,V)=0$ implies that $dV$ is
a multiple of $dU$ over $\C(X,Y)$. Evaluation on $E$ would give
$EV=0$. Interchanging the two polynomials or the two variables
gives all four axis assertions.

Now $A=d_w(P)$ and $B=d_w(Q)$ are both at least $\max(1,u)$.
Hence $A+B>u+1$, using the degree assumptions when $u=1$.
It follows that $J(U,V)=0$ for the two initial forms. Applying
Euler's identity to the proportional gradients gives
$B V\,dU=A U\,dV$. If $A:B=r':t'$ in lowest terms, then
$U^{t'}/V^{r'}$ has zero differential and is constant. Unique
factorization gives the required powers with exponents $r',t'$.

Finally, extend the two maxima to real $u$ by the same formulas.
They are positive continuous piecewise linear functions. On each common open interval of
linearity their maximizing exponents are fixed. At a rational point
there the two monomials have proportional exponents by the preceding
calculation. Thus the ratio of the maxima is constant on that
interval. Continuity identifies every ratio with its value at $u=1$.
\end{proof}

We use two consequences of the negative-slope edge theorem
\cite[Theorem~1]{MW}. For a polynomial admitting a mate, its
highest ordinary form has at most two distinct linear factors.
If there are two, their multiplicities are unequal. To include
a monomial leading form, first apply Proposition~\ref{prop:generic}
so that the ordinary top face is an edge. Linear changes preserve
factor multiplicities. Also, an edge with normal $(1,v)$, $v>1$, implies $v\in\Z$ and has face
polynomial
\begin{equation}\label{eq:MW}
                  c x^p(y+\alpha x^v)^q,
       \qquad c\alpha\ne0,\quad p\ge0,\quad q\ge1.
\end{equation}
We use the version with the variables interchanged as well.
Multiplying a mate by a scalar normalizes the determinant to one.

If a nonlinear polynomial $f$ has an affine mate,
Lemma~\ref{lem:mate} in linear coordinates gives $f=A+P(L)$
with $J(L,A)\ne0$ and $\deg P>1$. This polynomial meets both
axes away from the origin, whether $L$ is an axis variable or
involves both variables. The same assertion for a nonlinear mate
follows from Lemma~\ref{lem:power}. Thus a triangular $N(f)$ has
its two nonzero vertices on the axes. After interchanging variables
if necessary, the outer normal of the oblique edge is proportional
to $(1,k)$ with $k\ge1$. When $k>1$, \eqref{eq:MW} makes $k$
integral. Thus $N(f)=T_{k,b}$, where $b$ is the $y$-intercept. For $k>1$
the endpoint on the $y$-axis forces $p=0$, so
\begin{equation}\label{eq:tilt}
                 f_{[kb]}=c(y+\alpha x^k)^b.
\end{equation}
An affine $f$ has a segment or $\Delta_1$ as its polygon.

\Needspace{10\baselineskip}

\subsection{Moving the supporting line}
In the next lemma $X$ has weight $k$ and $Y$ has weight one.
The ratio $r:t$ is always taken in lowest terms, as in
Lemma~\ref{lem:power}. For a polynomial $P$ write $P_{[a]}$ for its
component of weight $a$ in the specified grading.

\begin{lemma}[An estimate from the adjacent face]\label{lem:turn}
Under the hypotheses of Lemma~\ref{lem:power}, let
$w=(k,1)$ with $k\in\Z_{\ge1}$, and put $N=d_w(P)$.
Suppose the least $X$-exponent in $\init_w P$ is $p>0$.
Let $\ell$ be the smallest positive drop from $N$ to the weight of
a term of $P$. Then $r\mid p$, and every $(i,j)\in\Supp(P)$ satisfies
\begin{equation}\label{eq:wedge}
                 i\ \ge\ p-\frac{p}{r\ell}\,(N-ki-j).
\end{equation}
In particular, $X^{p-p/r}\mid P_{[N-\ell]}$. Moreover, if
$j_0=\deg_Y P(0,Y)$, then
\[
             j_0\in r\Z_{>0},\qquad r\ell+j_0\le N.
\]
\end{lemma}

\begin{proof}
\emph{The endpoint and the next supporting line.}
Write $\delta_{ij}=N-ki-j$ for the drop in the original weight.
All these numbers are nonnegative, with equality precisely on the
initial face. The point
\[
                         V=(p,N-kp)
\]
is its endpoint of smallest $X$-exponent. Since $\init_w P$ is an
$r$th power up to a scalar, its order at $X=0$ is a multiple of
$r$. This proves $r\mid p$.

Lemma~\ref{lem:power} gives a point $(0,j_0)$ of the support with
$j_0>0$. As $p>0$, every point with $i<p$ lies strictly below
the initial face. Thus $\ell$ exists. We may also define the
positive rational number
\[
 \epsilon=\min_{\substack{(i,j)\in\Supp(P)\\ i<p}}
                          \frac{\delta_{ij}}{p-i}.
\]
For the weight $w_\tau=(k-\tau,1)$ the difference between the
weights of $V$ and $(i,j)$ is
\[
 w_\tau\cdot V-w_\tau\cdot(i,j)=\delta_{ij}-\tau(p-i).
\]
If $i>p$, this is positive for every $\tau>0$. If $i=p$, it
vanishes only at $V$. For $i<p$ it is positive when
$0\le\tau<\epsilon$ and nonnegative when $\tau=\epsilon$,
with equality at a minimizer. Thus $V$ is the unique maximizer
for $0<\tau<\epsilon$. At $\tau=\epsilon$ a second point joins
$V$ on the supporting line, and $p$ is now the \emph{largest}
$X$-exponent on the face.

\smallskip
\noindent\emph{The second exponent on the new face.}
Put $w'=w_\epsilon$. Lemma~\ref{lem:power} applies even if
$k-\epsilon\le0$ and gives $\init_{w'}P=cH^r$ with the same $r$
as before. The face has at least two distinct $X$-exponents, so
$H$, viewed as a polynomial over $\C[Y]$, does as well. Write
\[
 H=A(Y)X^h+B(Y)X^{h-q}+\text{terms of lower $X$-degree},
 \qquad AB\ne0,\quad h=p/r,\quad 1\le q\le h.
\]
To lower the highest exponent $rh=p$ in the product $H^r$ by
exactly $q$, one must take the second term from exactly one factor
and the leading term from all other factors. Using two nonleading
terms would lower it by at least $2q$. Thus the coefficient of
$X^{p-q}$ in $cH^r$ is $crA^{r-1}B\ne0$, and no exponent lies
strictly between $p-q$ and $p$.

Let $(p-q,j')$ be the corresponding point of the new face.
The equality of its $w'$-weight with that of $V$ gives
$\delta_{p-q,j'}=\epsilon q$. This is a positive drop in the
\emph{original} grading. It need not be the smallest such drop.
What we use is
\[
               \ell\le\epsilon q\le\epsilon p/r.
\]

\smallskip
\noindent\emph{Returning to the original grading.}
For $i<p$, the definition of $\epsilon$ now gives
\[
       \delta_{ij}\ge\epsilon(p-i)\ge\frac{r\ell}{p}(p-i).
\]
Rearranging proves \eqref{eq:wedge}. For $i\ge p$ it follows from
$\delta_{ij}\ge0$. On the first lower layer $\delta_{ij}=\ell$,
so every term there contains $X^{p-p/r}$.

Finally, \eqref{eq:wedge} at $(0,j_0)$ gives
$r\ell\le N-j_0$. For sufficiently negative rational $u$, the
unique maximizer of $ui+j$ is $(0,j_0)$, since the support is
finite. The corresponding initial form is a nonzero multiple
of $Y^{j_0}$ and is an $r$th power up to a scalar by
Lemma~\ref{lem:power}. Hence $r\mid j_0$.
\end{proof}

\subsection{Divisibility and the gap}
For an irreducible polynomial $L$ and a nonzero polynomial $U$,
let $\ord_L(U)$ denote the largest integer $a$ with $L^a\mid U$.
Subscripts without brackets denote ordinary homogeneous components.

\begin{theorem}[Divisibility and a sharp gap bound]\label{thm:ordinary}
Let $(f,g)$ be a Jacobian pair of degrees $m,n>1$. Set
$d=\gcd(m,n)$, $r=m/d$ and $t=n/d$. There is a form $H$ of degree
$d$ such that $f_m=cH^r$ and $g_n=c'H^t$, with $c,c'\in\cs$.
Let $s<m$ be the largest index with $f_s\ne0$, and put $\ell=m-s$.
Then
\begin{equation}\label{eq:div}
       H^{r-1}\mid f_s,\qquad 1\le\ell\le d-1,
       \qquad s\ge m-d+1.
\end{equation}
If $L$ is a linear factor of $H$ of multiplicity $e$, every
nonzero $f_{m-j}$, $0\le j\le m$, satisfies
\begin{equation}\label{eq:layers}
          \ord_L(f_{m-j})\ge
          \max\{0,\,re-\fl{ej/\ell}\}.
\end{equation}
Moreover, the restriction of $f$ to each such line $L=0$ has
positive degree divisible by $r$ and at most $r(d-\ell)$.
In particular it has degree exactly $r$ if $\ell=d-1$.
All assertions hold with the components interchanged.
\end{theorem}
\begin{proof}
Apply Lemma~\ref{lem:power} with $w=(1,1)$ to obtain $H$.
The nonzero linear part of $f$ ensures that $s$ exists.
Fix a factor $L$ and take $X=L$ and a complementary linear form
$Y$ as coordinates. This substitution preserves every ordinary
homogeneous degree and the nonvanishing of every component.
In these coordinates $p=\ord_X(f_m)=re$ and $N=m=rd$.

Every term of $f_{m-j}$ has drop $j$. By \eqref{eq:wedge} its
$X$-exponent is at least $re-ej/\ell$. Taking the least possible
integer exponent and returning to $x,y$ gives \eqref{eq:layers}.
For $j=\ell$ this is $\ord_L(f_s)\ge(r-1)e$. Multiplying over
the pairwise nonassociate linear factors of $H$ gives the
divisibility in \eqref{eq:div}.

In the same coordinates $j_0=\deg_Y f(0,Y)$ is the degree of the
restriction of the original $f$ to $L=0$. The last assertion of
Lemma~\ref{lem:turn} gives
\[
                    r\le j_0\le m-r\ell=r(d-\ell),
                    \qquad r\mid j_0.
\]
This proves the gap bound and the assertion about equality.
\end{proof}

\Needspace{8\baselineskip}
\begin{cor}\label{cor:quotient}
With the notation of Theorem~\ref{thm:ordinary}, suppose $1<m<n$.
If $u$ is the largest index below $n$ with $g_u\ne0$, then
\[
       u\ge n-d+1>n-m,\qquad \frac{g_n}{f_m}\mid g_u .
\]
\end{cor}
\begin{proof}
Apply Theorem~\ref{thm:ordinary} to $(g,f)$. Since $d\le m$ and
$t>r\ge1$, the assertion follows from
$g_n/f_m=(c'/c)H^{t-r}$ and $H^{t-1}\mid g_u$.
\end{proof}

\begin{prop}[Divisibility for a tilted triangle]\label{prop:tilted}
Let $k>1$, $b\ge2$, $N(f)=T_{k,b}$ and
$f_{[kb]}=cL^b$ with $L=y+\alpha x^k$, $\alpha\ne0$.
Use coordinates $(X,Y)=(L,x)$ with weights $(k,1)$.
Suppose both $f$ and its mate $g$ are nonlinear in $X,Y$.
Then $\init_{(k,1)}g=c'X^a$ for an integer $a\ge1$ in these
coordinates. With $d=\gcd(a,b)$ and $\ell=kb-s$ as in
\eqref{eq:layer}, one has
\begin{equation}\label{eq:weighted}
 L^{b-d}\mid f_{[s]},\qquad
 1\le\ell\le kd-1,\qquad
 \ord_L(f_{[kb-j]})\ge\max\{0,b-\fl{dj/\ell}\}
\end{equation}
whenever the indicated component is nonzero. If $\ell=kd-1$,
then $\deg_x f(x,-\alpha x^k)=b/d$.
\end{prop}
\begin{proof}
The substitution $x=Y$, $y=X-\alpha Y^k$ and its inverse respect
the two gradings. They identify the homogeneous subspaces of each
weight, so they preserve the index $s$ and the gap $\ell$.
In $X,Y$ the leading form of $f$ is $cX^b$.
By Lemma~\ref{lem:power} the leading form of $g$ is a power
of the same monomial up to a scalar, hence $c'X^a$ with $a>0$.
The ratio of their ordinary degrees in these coordinates equals
$kb:ka=b:a$. Its reduced numerator is $r=b/d$.
Apply Lemma~\ref{lem:turn} with $p=b$ and $N=kb$.
By \eqref{eq:wedge}, $\ord_L(f_{[kb-j]})\ge b-\fl{dj/\ell}$
for every nonzero layer. In particular, $\ord_L(f_{[s]})\ge b-d$
by taking $j=\ell$. Restricting to $X=0$ gives
\[
       r\le\deg_x f(x,-\alpha x^k)\le kb-r\ell=r(kd-\ell).
\]
This proves the bound and its equality case.
\end{proof}
\subsection{Classification at the extremal gap}\label{sec:extreme}
We retain the notation of Theorem~\ref{thm:ordinary}.
We first sharpen the gap estimate when $H$ has two distinct
factors. The key is to bound the difference between the two
highest exponents in a root of the adjacent face polynomial.

\begin{prop}[Two distinct factors]\label{prop:twofactor}
Suppose that $H$ has two distinct linear factors of multiplicities
$a<b$, so $d=a+b$. Then
\[
 \ell_f,\ell_g\ \le\ \fl{\frac{(d-1)(b-a)}{b}}
 \ \le\ d-2 .
\]
The first bound equals $d-2$ if $a=1$ and is at most $d-a-2$
if $a\ge2$.
\end{prop}
\begin{proof}
It suffices to estimate $\ell=\ell_f$. Take the two factors as
linear coordinates, so that $H=x^ay^b$ up to a scalar.
This preserves the occupied ordinary degrees and multiplies the
Jacobian by a nonzero constant.

\smallskip
\noindent\emph{The adjacent face.}
Apply Lemma~\ref{lem:turn} with $X=y$, $Y=x$, $k=1$ and least $X$-exponent $rb$ in the ordinary top form.
In the order $x,y$ the initial vertex is $(ra,rb)$. The adjacent
face has normal $(1,\eta)$, where
\[
 \eta=1-\epsilon,\qquad
 \epsilon=\min_{\substack{(i,j)\in\Supp(f)\\ j<rb}}
                  \frac{rd-i-j}{rb-j}.
\]
Since $j_0=\deg_x f(x,0)\ge r$ by Lemma~\ref{lem:turn}, we have
\[
 0<\epsilon\le\frac{rd-j_0}{rb}\le\frac{d-1}{b},\qquad
 S:=a+b\eta=d-b\epsilon\ge1 .
\]
In particular $(1-a)/b\le\eta<1$, so $-1<\eta<1$.

By Lemma~\ref{lem:power}, $\init_{(1,\eta)}f=C R^r$, with
$C\in\cs$ and $R$ homogeneous of weight $S$. Indeed the largest
and smallest weights in $R^r$ are $r$ times those in $R$.
The two highest $y$-exponents in $R$ are $b$ and $b-q$ for
some $1\le q\le b$. The second-exponent argument in the proof
of Lemma~\ref{lem:turn} gives $\ell\le\epsilon q$.
We claim that $q\le b-a$.

\smallskip
\noindent\emph{The auxiliary polynomial.}
Write $\eta=\sigma/\rho$ in lowest terms with $\rho>0$.
For the primitive normal $(\rho,\sigma)$ we have
\[
 \rho+\sigma=\rho(1+\eta)>0,\qquad
 d_{(\rho,\sigma)}(f)=\rho r S>0.
\]
These inequalities hold also for $\sigma\le0$. The transformed
pair has nonzero constant Jacobian and belongs to $\C[x,y]^2$.
Hence \cite[Theorem~2.6(1) and (2.7)]{VGG} gives a polynomial
$F\in\C[x,y]$ homogeneous of $(\rho,\sigma)$-weight
$\rho+\sigma$ with $J(F,C R^r)=C R^r$. Cancelling $CR^{r-1}$
gives $rJ(F,R)=R$. Thus $T=-rF$ satisfies
\[
             J(R,T)=R,\qquad d_{(1,\eta)}(T)=1+\eta.
\]

Set $p(z)=R(1,z)$ and $\tau(z)=T(1,z)$. In either homogeneous
polynomial the $y$-exponent determines the $x$-exponent. Hence
$\tau\ne0$ and the two highest exponents in $p$ are $b,b-q$.
Euler's identities at $(1,z)$ give
\[
 R_x(1,z)=Sp-\eta zp',\qquad
 T_x(1,z)=(1+\eta)\tau-\eta z\tau'.
\]
Substitution in the Jacobian identity yields
\begin{equation}\label{eq:facebracket}
              S p \tau'-(1+\eta)p'\tau=p .
\end{equation}
Since $1+\eta\ne0$, we have $p\mid p'\tau$. At a root of $p$
of multiplicity $e$, the derivative $p'$ has order $e-1$.
Thus every root of $p$, including zero if present, is a root of
$\tau$ (cf.~\cite[Proposition~2.11(1)]{VGG} for the nonzero roots).

\smallskip
\noindent\emph{Counting the nonzero roots.}
Let $\alpha_1,\ldots,\alpha_L$ be the distinct nonzero roots of
$p$, of multiplicities $m_1,\ldots,m_L$. We have $L\ge1$ since
$p$ has at least two terms. The coefficients at degrees
$b-1,\ldots,b-q+1$ vanish. Newton's identities for the monic
normalization of $p$ therefore give
\[
                 \sum_{i=1}^L m_i\alpha_i^j=0
                    \qquad (1\le j<q).
\]
A root at zero contributes nothing to these sums. If $L<q$,
the first $L$ equations have coefficient matrix
$(\alpha_i^j)_{1\le j,i\le L}$, whose determinant is
$\prod_i\alpha_i\prod_{i<k}(\alpha_k-\alpha_i)\ne0$.
This would force every $m_i$ to vanish. Consequently
\[
                   1\le q\le L\le N:=\deg\tau .
\]

\smallskip
\noindent\emph{The bound on $q$.}
If $N=1$, then $q=1\le b-a$. Suppose $N>1$. The coefficient
of degree $b+N-1>b$ in \eqref{eq:facebracket} gives
$SN=b(1+\eta)$, whence
\[
                       N=1+\frac{b-a}{S}.
\]
If $\eta\ne0$, then $1+\eta$ is not an integer because
$-1<\eta<1$. Thus no monomial of $T$ can have $y$-exponent zero.
The root $0$ of $\tau$ is distinct from the $L$ roots counted
above, so $q\le L\le N-1=(b-a)/S\le b-a$.

If $\eta=0$, then $S=a$ and $b=aN$. For $a\ge2$ we have
$N\le a(N-1)=b-a$. For $a=1$ we need only exclude $q=b=N$.
In that case $p$ is a binomial of degree $b$ with nonzero
constant term and has $b$ simple roots. They are all roots of
$\tau$, so $\tau$ is a scalar multiple of $p$. The left side of
\eqref{eq:facebracket} is then zero since $S=1$ and $\eta=0$,
a contradiction.

We have proved $q\le b-a$. Using $\ell\le\epsilon q$ and
interchanging $f,g$ gives the bound for both gaps. Finally,
\[
 \fl{\frac{(d-1)(b-a)}{b}}
     =d-1-a-\cl{\frac{a(a-1)}{b}},
\]
which gives the two stated cases.
\end{proof}

\Needspace{27\baselineskip}
\begin{lemma}[A pure power at the extremal gap]\label{lem:puregap}
Let $(P,Q)$ be a Jacobian pair, both nonlinear in coordinates
$X,Y$. For positive integers $k,D,r,t$ with $\gcd(r,t)=1$,
suppose that
\[
       \init_{(k,1)}P=cX^{rD},\qquad \init_{(k,1)}Q=c'X^{tD},
                       \qquad cc'\ne0.
\]
If the first positive drop in weight in $P$ is $kD-1$, then
$\deg_Y P=r$ and $\deg_Y Q=t$, both with nonzero constant
leading coefficients in $Y$. Moreover $\min(r,t)=1$ and
$(P,Q)$ is an automorphism.
\end{lemma}
\begin{proof}
Lemma~\ref{lem:power} identifies the ordinary degree ratio as
$r:t$. Apply \eqref{eq:wedge} with $p=rD$, $N=krD$ and
$\ell=kD-1>0$. For each $(i,j)\in\Supp(P)$ it gives
\[
 i\ge rD-\frac{D}{kD-1}(krD-ki-j)
 \quad\Longleftrightarrow\quad i+Dj\le rD .
\]
Moreover, Lemma~\ref{lem:turn} gives
$r\le\deg_Y P(0,Y)\le krD-r(kD-1)=r$. Thus $\deg_Y P=r$,
and the coefficient of $Y^r$ is a nonzero constant.
The weights $(1/D,1)$ and $(0,1)$ both give $P$ degree $r$.
By Lemma~\ref{lem:power} they both give $Q$ degree $t$.
Consequently $\deg_Y Q=t$ and the coefficient of $Y^t$ is also
a nonzero constant.

If either $r$ or $t$ is one, the corresponding polynomial is
a coordinate and Lemma~\ref{lem:mate} applies. Suppose $r,t>1$.
Write $P=uY^r+V(X)Y^{r-1}+\cdots$ and replace $Y$ by
$Y-V(X)/(ru)$ in both entries. The resulting Jacobian pair
$(P^*,Q^*)$ has the same $Y$-degrees, and the entire coefficient
of $Y^{r-1}$ in $P^*$ is zero. Both entries are still nonlinear.
By Lemma~\ref{lem:power} at $(0,1)$ their ordinary degree ratio
is $r:t$.

If $\deg P^*>r$, set
\[
              v=\max_{\substack{(i,j)\in\Supp(P^*)\\j<r}}
                            \frac{i}{r-j}>1 .
\]
The face for $(1,v)$ contains $(0,r)$ and a second point.
By Lemma~\ref{lem:power} at $(1/v,1)$ its polynomial is an
$r$th power up to a scalar. The root has $Y$-degree one and
weight $v$ for $(1,v)$. It must contain a pure $X$-term since
the face has a second point. Hence $v$ is integral and the face
polynomial is $u(Y+\alpha X^v)^r$ for some $\alpha\ne0$.
The term $ur\alpha X^vY^{r-1}$ contradicts the substitution.

We obtain $\deg P^*=r$ and thus $\deg Q^*=t$.
By \eqref{eq:div} the ordinary gap of $P^*$ is positive and
at most $\gcd(r,t)-1=0$, a contradiction.
\end{proof}

\begin{cor}[Weighted extremal gap]\label{cor:tiltedextreme}
Under the hypotheses and notation of Proposition~\ref{prop:tilted},
if $\ell=kd-1$, then $(f,g)$ is an automorphism and
$\min(a,b)=d$.
\end{cor}
\begin{proof}
In the graded coordinates $(X,Y)=(y+\alpha x^k,x)$ both
polynomials are nonlinear by hypothesis. Their initial forms
are $cX^b,c'X^a$ and the gap of $f$ is unchanged. Apply
Lemma~\ref{lem:puregap} with $D=d$, $r=b/d$, $t=a/d$, and
undo the change of coordinates.
\end{proof}

\Needspace{27\baselineskip}
\begin{proof}[Proof of Theorem~\ref{thm:extremal}]
By \eqref{eq:div} both gaps lie between $1$ and $d-1$, so $d\ge2$.
Assume \textup{(i)}. Interchanging the components if necessary,
we may suppose that $\ell_f=d-1$.
By \cite[Theorem~1]{MW}, the common form $H$ in
Theorem~\ref{thm:ordinary} has at most two distinct linear factors,
with unequal multiplicities if there are two.
Proposition~\ref{prop:twofactor} excludes this latter case.

Choose the unique factor up to scalars as $X$ and complete it
to linear coordinates $X,Y$. The leading forms are scalar
multiples of $X^m,X^n$, and a linear change preserves both gaps.
Apply Lemma~\ref{lem:puregap} with $k=1$, $D=d$, $r=m/d$ and
$t=n/d$. Since $\min(r,t)=1$, one component $U$ has degree $d$,
$Y$-degree one and constant leading coefficient in $Y$. Thus
\[
                U=uY+P(X),\qquad u\in\cs,\quad \deg P=d.
\]
We have not assumed that $U=f$. Since $(U,X)$ is an
automorphism, Lemma~\ref{lem:mate} gives $V=\gamma X+R(U)$ for
the other component, with $\gamma\in\cs$. As $\deg V>1$, the
polynomial $R$ has degree $j\ge1$.

We now compare the two gaps for any pair of this form.
Let $s<d$ be the highest degree with $U_s\ne0$. We have $s\ge1$
since $U_1$ contains $uY$. Write $A$ for the leading coefficient
of $R$. If $j>1$, the two highest components of $V$ are
\[
            V_{jd}=A U_d^j,\qquad
            V_{(j-1)d+s}=jA U_d^{j-1}U_s\ne0 .
\]
Indeed, the least positive drop in $U^j$ comes from choosing
$U_s$ once and $U_d$ in the other factors. The remaining powers
of $U$ and the term $\gamma X$ have degree at most $(j-1)d$.
If $j=1$, then $V=AU+\gamma X+R(0)$. For $s>1$ the component
$AU_s$ is unchanged, and for $s=1$ its term $AuY$ cannot be
cancelled by $\gamma X$. In all cases
\[
                         \ell_U=\ell_V=d-s .
\]
Hence \textup{(i)} forces $s=1$, giving exactly \textup{(iii)}.

Conversely, \textup{(iii)} gives $s=1$, so the same calculation
proves \textup{(ii)}, which implies \textup{(i)}. The degrees
are $d,jd$ and the two leading forms are powers of $X$ up to
scalars. Finally, the inverse in these coordinates is given by
\[
         X=\frac{V-R(U)}{\gamma},\qquad
         Y=\frac{U-cX^d-vX-\beta}{u}.\qedhere
\]
\end{proof}

\Needspace{11\baselineskip}
\section{Classification of triangular boundary supports}\label{sec:class}

We first record how a multiplicity forces terms to appear. If $U$ is
a nonzero polynomial of weight $s$ for $(1,k)$, put $U^*(z)=U(1,z)$.
Every exponent $j$ of $z$ determines the unique exponent $i=s-kj$
of $x$. Thus passage to $U^*$ preserves the number of terms.
The univariate inequality used below is classical. See Brindza
\cite[Lemma~1]{Brindza} and Mattarei \cite[Lemma~1]{Mattarei}.
We include a proof to keep track of the pure monomials.

\begin{lemma}[Counting terms]\label{lem:count}
Let $U$ be a nonzero $(1,k)$-homogeneous polynomial of weight $s$.
If $(y+\alpha x^k)^q\mid U$, with $\alpha\ne0$ and $q\ge1$,
then $\#\Supp(U)\ge q+1$. At least $q-1$ terms are mixed,
and at least $q$ are mixed if $k\nmid s$.
\end{lemma}
\begin{proof}
The polynomial $U^*$ has a root of multiplicity at least $q$ at
$z_0=-\alpha\ne0$. If it had $h\le q$ terms of distinct exponents
$j_1,\ldots,j_h$, apply $(z\,d/dz)^i$ for $0\le i<h$ and evaluate
at $z_0$. The resulting homogeneous linear system for the coefficients
multiplied by $z_0^{j_\nu}$ has Vandermonde matrix
$(j_\nu^i)_{i,\nu}$. The determinant is nonzero because the $j_\nu$
are distinct, a contradiction. Thus $U$ has at least $q+1$ terms.
At most two monomials are pure, and the pure $y$-power requires
$k\mid s$.
\end{proof}

\subsection{Keeping the restricted component fixed}
We fix $f$ and reduce its mate. Starting with $g$, subtract a scalar
multiple of a positive power of $f$ whenever this lowers the
relevant degree.
Each replacement $g\mapsto g-cf^j$ preserves both $J(f,g)$ and
$\C[f,g]$. A strictly decreasing sequence of positive integer degrees
terminates. We denote the final mate by $h$. When the degree is
ordinary and $\deg f>1$, we have
\begin{equation}\label{eq:reduced}
                  \deg f\nmid\deg h.
\end{equation}
Indeed, if $\deg h=j\deg f$, the top forms in
Lemma~\ref{lem:power} allow another subtraction. The same argument
works for positive integer weights whenever both polynomials in
the chosen coordinates are nonlinear. We treat affine mates
separately. The procedure works in either order of the original
degrees. We impose the support condition only on the fixed
component $f$. A reduction need not preserve the support of $g$.

\Needspace{8\baselineskip}
\begin{proof}[Proof of Theorem~\ref{thm:main}]
Condition (iii) gives (ii) by expansion, and (ii) gives (i)
because the only boundary points strictly below the oblique edge
are on the axes. We prove (i) implies (iii).

\smallskip
\noindent\emph{The case $b=2$.}
For every $k$ the coefficient of $y^2$ is a nonzero constant.
Completing the square gives
\[
             f=c(y+P(x))^2+Q(x),\qquad \deg P\le k.
\]
On $y=-P(x)$ the gradient is $(Q'(x),0)$, so $Q=ax+\beta$
with $a\ne0$. Since $x^{2k}$ occurs, $\deg P=k$. Write
$P=\alpha x^k+P_0$ and $L=y+\alpha x^k$.
If $P_0$ has degree $j$ with $0<j<k$, the first layer is
$2c\,\lc(P_0)x^jL$ of weight $k+j$, which has a mixed
term. Indeed $k+j>2j$ and $k+j>1$, so neither $P_0^2$ nor
$Q$ can cancel this layer. Hence $P_0$ is constant or zero. This gives (iii) for $k>1$,
and for $k=1$ the linear part is independent of $L$ because
$a\ne0$.

\smallskip
\noindent\emph{The case $b\ge3$, $k=1$.}
Reduce the mate by ordinary degree. If $\deg h>1$, let
$d=\gcd(b,\deg h)$ and $r=b/d\ge2$. By
Theorem~\ref{thm:ordinary}, $f_b=cH^r$ and $H^{r-1}\mid f_s$.
Neither $x$ nor $y$ divides $H$ because both pure powers occur.
By the two-factor theorem the largest multiplicity $e$ in $H$
satisfies $e>d/2$, including when there is a single factor. Hence
\begin{equation}\label{eq:maxorder}
                  (r-1)e> (r-1)d/2\ge b/4 .
\end{equation}
In fact $(r-1)e\ge2$, since equality to one would give $r=2$,
$e=1$, $d=1$ and $b=2$. Lemma~\ref{lem:count} now contradicts (i).

Thus $h$ is affine. With $L$ its linear part, the Jacobian identity
gives $f=A+P(L)$ where $J(L,A)\ne0$. Both coefficients of $L$
are nonzero. Any term of $P$ of degree between $2$ and $b-1$,
taking the highest such degree, would give a mixed term in the
first layer. Absorbing the affine terms gives (iii).

\smallskip
\noindent\emph{The case $b\ge3$, $k>1$.}
Use \eqref{eq:tilt} and put $X=L=y+\alpha x^k$, $Y=x$. In these
coordinates $f$ has highest $(k,1)$-form $cX^b$ and is nonlinear.
The substitution preserves the layer index $s$. We reduce the mate
by this weight, testing whether it is affine in $X,Y$ at each step.
All assertions about mixed monomials will be made back in $x,y$. If the reduced $h$ is nonlinear in $X,Y$, then
Proposition~\ref{prop:tilted} gives its highest form $c'X^a$.
We have $b\nmid a$, since otherwise a further subtraction is
possible. Thus $d=\gcd(a,b)\le b/2$ and $L^{b-d}\mid f_{[s]}$.
As $b-d\ge2$, Lemma~\ref{lem:count} again contradicts (i).

Suppose instead that $h$ is affine in $X,Y$. Its $X$-coefficient
is nonzero, since a mate depending only on $Y$ would force
$f_X$ to be constant. After scaling and translating $h$ we have
\[
                 h=X+uY,\qquad f=aY+P(X+uY),\qquad a\ne0 .
\]
Here $P$ has degree $b$ and leading coefficient $c$. If $u\ne0$,
the first term below $cX^b$ is $cbuYX^{b-1}$ of weight
$k(b-1)+1$. All lower powers of $X+uY$ have weight at most
$k(b-1)$. Returning to the original coordinates gives a mixed term
in $xL^{b-1}$. Consequently $u=0$. As in the ordinary case,
no power of $L$ of exponent $2$ through $b-1$ can remain. This is
(iii).

In (iii) the pair $(f,L)$ is an automorphism. For $k=1$ recover
$A=f-cL^b-\beta$ and solve for $x,y$ using $L,A$. For $k>1$ recover
\[
          x=(f-cL^b-eL-\beta)/a,\qquad y=L-\alpha x^k .
\]
Lemma~\ref{lem:mate} gives all mates, so for the original pair
one first uses $L=(g-R(f))/\gamma$. Finally, if $b=1$, the
triangle itself gives $f=ay+P(x)$ with $a\ne0$ and the assertion
follows from Lemma~\ref{lem:mate}.
\end{proof}

\begin{cor}\label{cor:both}
If both supports are on the boundaries of their triangular Newton
polygons, the pair is a polynomial automorphism. In fact it suffices
that one component have a triangular polygon and boundary support.
The conclusion also holds if either polygon is a segment.
\end{cor}
\begin{proof}
Apply Theorem~\ref{thm:main}. For a segment, the nonzero linear part
puts an axis unit vector in the support. The whole segment lies on
that axis since it contains the origin. A univariate polynomial with
a mate has degree one.
\end{proof}

\begin{remark}
For $b\ge3$ one can replace (i) by the condition
$\#\Supp(f_{[s]})\le2$. Indeed both nonlinear cases above force
at least three terms. In the affine cases a power $L^j$, $j\ge2$,
has $j+1$ terms, and $xL^{b-1}$ has $b$ terms. For $b=2$ the two-term test need
not imply the normal form in~(iii). With $k>1$, put
$f=(y+x^k+x)^2+x$ and $g=y+x^k+x$. Then $J(f,g)=1$ and
$f_{[k+1]}=2x(y+x^k)$ has two terms, one of them mixed.
\end{remark}

\section{Two boundary supports without a shape hypothesis}\label{sec:general}

We now prove Theorem~\ref{thm:both}. Two uses of similarity must
be distinguished. The original pair compares the two given polygons.
Reducing a mate while fixing one component gives information about
that component alone. The reduced mate need not have boundary
support.

\begin{lemma}[Vertices and corresponding faces]\label{lem:vertices}
Let $(f,g)$ be a Jacobian pair of degrees $m,n>1$. Then $N(g)=(n/m)N(f)$.
If the pair is a counterexample, there is an integer $r_f\ge2$
such that all vertices of $N(f)$ lie in $r_f\Z^2$. For every weight
with a positive entry, its face polynomial is a power of exponent
$r_f$ up to a constant. The analogous assertion holds separately
for $g$.
\end{lemma}
\begin{proof}
Lemma~\ref{lem:power} gives proportional maxima in all rational
directions with a positive entry. For directions with both entries
nonpositive the maxima on the polygons are zero. Continuity and
the characterization of a compact convex set by its supporting
half-planes give the homothety.

Fix $f$ and reduce the mate by ordinary degree as in
\eqref{eq:reduced}. The resulting pair $(f,h)$ is still a
counterexample. Thus $\deg h>1$ and
$r_f=m/\gcd(m,\deg h)\ge2$. The assertions follow from
Lemma~\ref{lem:power} since each face can be exposed by a rational
weight of the same sign pattern. For each nonzero vertex use a rational
weight exposing only that vertex. Such a weight has a positive entry
since the polygon contains the origin. The same argument fixes $g$
and reduces its mate.
\end{proof}

\begin{lemma}[Equal degrees]\label{lem:equal}
Let $(f,g)$ be a Jacobian pair with $\deg f=\deg g=m>1$
and write $g_m=cf_m$.
If the coefficients of $g$ and $cf$ agree at every interior lattice
point of their common polygon, then $(f,g)$ is an automorphism.
In particular this holds for two boundary supports.
\end{lemma}
\begin{proof}
Lemmas~\ref{lem:power} and~\ref{lem:vertices} give $c$ and the
common polygon $K=N(f)=N(g)$. Put $h=g-cf$,
so $\deg h<m$. If $h$ is affine the assertion
is immediate. Otherwise $N(h)=\lambda K$ with
$0<\lambda=\deg h/\deg f<1$, while $\Supp(h)\subseteq\partial K$.
Every point of $\lambda K$ with both coordinates positive lies
in the interior of $K$. By Lemma~\ref{lem:power}, $K$ contains
positive segments on both axes, so those axes support the only
edges through the origin. The supporting inequalities on
edges off the axes have strictly positive right-hand sides when
written with outward normals, so scaling makes them strict. Both
axis inequalities are strict as well. Thus $h$ is supported on
the axes. Proposition~\ref{prop:axes} applied to $(h,f)$ finishes
the proof.
\end{proof}

\begin{lemma}[An edge of negative slope]\label{lem:generalface}
Suppose $(f,g)$ is a counterexample and
$\Supp(f)\subseteq\partial N(f)$. On every edge of $N(f)$ of
negative slope each irreducible factor of the face polynomial
other than $x,y$ has multiplicity exactly two.
\end{lemma}
\begin{proof}
After interchanging the variables, the edge has normal $(1,k)$
with $k\ge1$ integral, by \cite[Theorem~1]{MW}. A non-axis
factor has the form $L=y+\alpha x^k$, $\alpha\ne0$. Such a
factor exists since the face contains at least two terms. Write
$p$ for its multiplicity and let $(f,h)$ be the reduced pair used
in Lemma~\ref{lem:vertices}. Then $r_f\mid p$.

Set $(X,Y)=(L,x)$ and give these variables weights $(k,1)$.
Since the change is graded, dividing the original leading form by
$L^p$ leaves a factor whose transform is not divisible by $X$.
Thus the least $X$-exponent in the new leading form of $f$ is $p$.
The transformed pair remains a counterexample, hence both its
components are nonlinear. Their reduced ratio of ordinary degrees
in $X,Y$ still has numerator $r_f$. Indeed, by
Lemma~\ref{lem:power} it equals the ratio of their $(k,1)$-degrees,
which is unchanged from the original $(1,k)$-degrees by the graded
substitution. In the original coordinates that ratio is
$\deg f:\deg h$.

Let $M=d_{(1,k)}(f)$. We have $M\ge kp\ge2k$, and the nonzero
linear part ensures a first nonzero layer of weight $s$ with
$0<s<M$. Here brackets refer to the weight $(1,k)$ in $x,y$.
Applying Lemma~\ref{lem:turn} in $X,Y$ and undoing the graded
substitution gives $L^{p-p/r_f}\mid f_{[s]}$.
The line $i+kj=s$ meets the boundary in just two points, since its
level is strictly between the minimum and maximum on the polygon.
Thus Lemma~\ref{lem:count} gives $p-p/r_f+1\le2$.
Since $r_f\ge2$ and $p$ is a positive multiple of $r_f$, this
forces $p=r_f=2$.
\end{proof}

\subsection{The two coefficients at an axis}
In the remaining case the polygons need not have an oblique edge
with positive normal. Instead we examine the coefficients of $x^0$
and $x^1$ in the Jacobian. The first forces $f_y(0,0)\ne0$ after
interchanging the axes, while the second forces $f_y(0,0)=0$.

\begin{lemma}[The case of no negative-slope edge]\label{lem:axisjet}
Let $(f,g)$ be a Jacobian pair of unequal degrees. Suppose
$\Supp(f)\subseteq\partial N(f)$ and
$\Supp(g)\subseteq\partial N(g)$. If neither polygon has an edge
of negative slope, then $(f,g)$ is an automorphism.
\end{lemma}
\begin{proof}
Suppose there is a counterexample. Interchange the components so
that $m=\deg f<n=\deg g$. We have $m>1$ by Lemma~\ref{lem:mate}.
In what follows an axis intercept means
the nonzero endpoint of the intersection of a polygon with that
axis.

\smallskip
\noindent\emph{Step 1. The first two columns of each support.}
By Lemmas~\ref{lem:power} and~\ref{lem:vertices}, each polygon
has both axis intercepts and their nonzero coordinates are at
least two. In particular $\deg_x f,\deg_y f\ge2$. We may choose
the order of the variables so that $\deg_x f>2$. Indeed, if both
partial degrees were two, Lemma~\ref{lem:vertices} would put all
vertices of $N(f)$ in $\{0,2\}\times\{0,2\}$. The vertices
$(0,0),(2,0),(0,2)$ are present. Without $(2,2)$ there would
be an edge of slope $-1$. With $(2,2)$ the top homogeneous form
would be a nonzero multiple of $x^2y^2$, contrary to the unequal
multiplicities in the two-factor theorem of
Section~\ref{sec:edge}. By homothety, $\deg_x g>2$ as well.

With this choice of axes, set $C=J(f,g)\in\cs$ and expand in powers of $x$,
\[
\begin{aligned}
 f&=P(y)+xF_1(y)+x^2 F_2(y)+\cdots,\\
 g&=Q(y)+xG_1(y)+x^2 G_2(y)+\cdots .
\end{aligned}
\]
Put $p=\deg P$ and $q=\deg Q$. Since $N(g)=(n/m)N(f)$, their
$y$-intercepts give $q=(n/m)p$, so $2\le p<q$.
The upper edge leaving $(0,p)$ to the right has equation
$j=p+\sigma i$ with $\sigma\ge0$. Its other endpoint has positive
first coordinate divisible by $r_f\ge2$ in the notation of
Lemma~\ref{lem:vertices}. The edge therefore extends at least to
$i=2$. The corresponding edge of $N(g)$ lies on $j=q+\sigma i$
and also extends at least to $i=2$.

For $i=1,2$ the line of first coordinate $i$ is strictly between
the two vertical supporting lines of each polygon. Hence it meets
each boundary only at the endpoints of its vertical section.
The lower endpoint has height zero because the $x$-intercepts
are at least two. The upper endpoint is on the edge just described,
even when $i=2$ is the first coordinate of its terminal vertex.
The two boundary hypotheses now give
\[
\begin{aligned}
 [y^j]F_i\ne0 &\ \Longrightarrow\ j\in\{0,p+i\sigma\},\\
 [y^j]G_i\ne0 &\ \Longrightarrow\ j\in\{0,q+i\sigma\}
                  \qquad (i=1,2).
\end{aligned}
\]
Here $[y^j]$ denotes coefficient extraction. A nonintegral height
cannot contribute a term.

\smallskip
\noindent\emph{Step 2. Both linear coefficients of $f$ are nonzero.}
Primes denote derivatives with respect to $y$. Taking the constant
term in $x$ of $J(f,g)$ gives
\begin{equation}\label{eq:axiszero}
                 F_1 Q'-G_1 P'=C .
\end{equation}
Put $a=F_1(0)$ and $c=G_1(0)$. Step~1 shows that $F_1-a$ and
$G_1-c$ are divisible by $y^p$, so that
\[
                      aQ'-cP'\equiv C\pmod{y^p}.
\]
If $a=0$, then $c\ne0$. The polynomial $-cP'-C$ has degree
$p-1<p$ and is divisible by $y^p$, hence it is zero. This would
make $P'$ constant, contrary to $p\ge2$. Thus $f_x(0,0)=a\ne0$.

To obtain the other coefficient, put
$\widehat P(x)=f(x,0)$, $\widehat Q(x)=g(x,0)$ and
$\widehat p=\deg\widehat P$. The $x$-intercepts give
$2\le\widehat p<\deg\widehat Q$. With $x,y$ interchanged, the
argument for the first column in Step~1 still applies. It requires
only $\deg_y f,\deg_y g>1$, even if one of them is two.
Now the determinant has sign $-C$, and the congruence reads
\[
 f_y(0,0)\widehat Q'(x)-g_y(0,0)\widehat P'(x)
                         \equiv -C\pmod{x^{\widehat p}},
\]
where these derivatives are taken in $x$. The same degree argument
gives
\begin{equation}\label{eq:bothlinear}
                      P'(0)=f_y(0,0)\ne0.
\end{equation}

\smallskip
\noindent\emph{Step 3. Cancellation in the constant coefficient.}
If both $F_1,G_1$ were constant, the term of degree $q-1$ in
$aQ'$ could not cancel against $cP'$, since $a\ne0$ and $p<q$.
If just one were nonconstant, it would contribute a term of degree
$p+q+\sigma-1>q-1$ to \eqref{eq:axiszero} with no term of equal
degree in the other product. Thus both are nonconstant. In
particular $p+\sigma$ is integral, so $\sigma$ is a nonnegative
integer. The two columns found in Step~1 have the form
\[
\begin{aligned}
 F_1&=a+B y^{p+\sigma}, & G_1&=c+D y^{q+\sigma},\\
 F_2&=e+H y^{p+2\sigma}, & G_2&=l+K y^{q+2\sigma},
\end{aligned}
\qquad BD\ne0 .
\]
We impose no nonvanishing assumption on $e,H,l,K$. To isolate the
cancellation between the two highest products in
\eqref{eq:axiszero}, set
\[
 E=Q'-(D/B)y^{q-p}P'\in\C[y].
\]
Then $By^{p+\sigma}E=C-aQ'+cP'$. The right-hand side has degree
at most $q-1$, so
\[
                       \deg E\le q-1-p-\sigma .
\]
This estimate also covers $E=0$ with our convention on its degree.

\smallskip
\noindent\emph{Step 4. The coefficient of $x$ gives a contradiction.}
The products $f_xg_y$ and $f_yg_x$ have linear coefficients
$2F_2Q'+F_1G_1'$ and $2G_2P'+F_1'G_1$, respectively. Thus
\begin{equation}\label{eq:axisone}
 0=2F_2Q'-2G_2P'+F_1G_1'-G_1F_1'.
\end{equation}
Direct differentiation gives
\[
\begin{aligned}
 F_1G_1'-G_1F_1'
   ={}& BD(q-p)y^{p+q+2\sigma-1}\\
      &+aD(q+\sigma)y^{q+\sigma-1}
        -cB(p+\sigma)y^{p+\sigma-1}.
\end{aligned}
\]
In $2F_2Q'$, use $Q'=E+(D/B)y^{q-p}P'$ only in the term
$2Hy^{p+2\sigma}Q'$. Substituting into \eqref{eq:axisone} gives
\begin{equation}\label{eq:axislast}
 0=y^{q+2\sigma}
 \left[2\left(\frac{HD}{B}-K\right)P'
             +BD(q-p)y^{p-1}\right]+R ,
\end{equation}
where
\[
\begin{aligned}
 R={}&2eQ'-2lP'+2Hy^{p+2\sigma}E\\
     &+aD(q+\sigma)y^{q+\sigma-1}
                     -cB(p+\sigma)y^{p+\sigma-1}.
\end{aligned}
\]
The term involving $E$ has degree at most
$p+2\sigma+(q-1-p-\sigma)=q+\sigma-1$. Every other term of $R$
satisfies the same bound. Consequently
\[
                    \deg R\le q+\sigma-1<q+2\sigma,
\]
including when $\sigma=0$. In \eqref{eq:axislast}, the first
summand is divisible by $y^{q+2\sigma}$, so $R=0$ and the entire
bracket vanishes. Since $BD(q-p)\ne0$, this forces
$HD/B-K\ne0$ and
\[
         P'(y)=-\frac{BD(q-p)}{2(HD/B-K)}\,y^{p-1}.
\]
As $p\ge2$, we get $P'(0)=0$, contradicting
\eqref{eq:bothlinear}.
\end{proof}

\begin{proof}[Proof of Theorem~\ref{thm:both}]
Suppose a counterexample satisfies both boundary conditions.
Both degrees exceed one by Lemma~\ref{lem:mate}, and they are
unequal by Lemma~\ref{lem:equal}. If one polygon has an edge of
negative slope, homothety gives a corresponding edge of the other
polygon. By Lemma~\ref{lem:power}, the face polynomials of the
original pair are powers of the same polynomial, and the
multiplicities of any non-axis factor are in the ratio of the two
degrees. Such a factor exists because a face supported on an
edge has at least two terms. Applying Lemma~\ref{lem:generalface}
separately to $f$ and $g$ makes both multiplicities two, a
contradiction. If neither polygon has an edge of negative slope,
Lemma~\ref{lem:axisjet} gives the contradiction.
\end{proof}

\section{Interior support in a possible counterexample}\label{sec:bounds}

For the standard triangle the proof of Theorem~\ref{thm:main}
already gives a bound in terms of the degree of the reduced mate. A tilted triangle
requires an additional step because the greatest common divisor of
the weighted degrees is a multiple of $k$.

\begin{lemma}[Recovering the two heights]\label{lem:depress}
Suppose a Jacobian pair $(P,Q)$ is a counterexample and both
polynomials have nonzero constant leading coefficients in $y$.
Put $b=\deg_y P$ and $a=\deg_y Q$. Then a common substitution
$y\mapsto y+S(x)$ makes their ordinary degrees $b,a$, respectively.
In particular $\gcd(a,b)\ge16$.
\end{lemma}
\begin{proof}
A polynomial independent of $y$ with a mate is affine, and a
polynomial linear in $y$ with constant leading coefficient is a
coordinate. Either possibility would contradict
Lemma~\ref{lem:mate}. Thus both $y$-degrees exceed one. Write
$P=c y^b+P_{b-1}(x)y^{b-1}+\cdots$ and set
$S=-P_{b-1}/(bc)$. Denote the transformed pair by $P',Q'$.
In $P'$ the coefficient of $y^{b-1}$ is zero.

If $\deg P'>b$, then
\[
         v=\max_{(i,j)\in\Supp(P'),\ j<b}\frac{i}{b-j}>1.
\]
The face for $(1,v)$ contains $(0,b)$ and at least one more
point. By \eqref{eq:MW} its polynomial is $c(y+\alpha x^v)^b$
with $v$ integral and $\alpha\ne0$. Its term
$cb\alpha x^v y^{b-1}$ contradicts the vanishing of the entire
coefficient of $y^{b-1}$ in $P'$. Hence $\deg P'=b$. Both transformed polynomials
are nonlinear. By Lemma~\ref{lem:power}, the ratio of their
ordinary degrees equals the ratio of their $y$-degrees, using
$u=0$. This gives $\deg P':\deg Q'=b:a$, so $\deg Q'=a$.
The substitution is an automorphism. Hence $(P',Q')$ is still a
counterexample, and \cite[Corollary~6.6]{VGG} applied to its
ordinary degrees gives $\gcd(a,b)\ge16$.
\end{proof}

\begin{proof}[Proof of Theorem~\ref{thm:interior}]
A component with $b=1$ gives an automorphism. Start with $b\ge2$
and reduce the mate as in Section~\ref{sec:class}, using ordinary
degree for $k=1$ and $(1,k)$-degree in $x,y$ for $k>1$.
Every resulting pair remains a counterexample. In particular the reduced mate
cannot become affine after any polynomial change of source
coordinates.

Let $h$ denote the reduced mate. For $k=1$, take $a=\deg h$.
The ordinary degrees of the counterexample $(f,h)$ are $b,a$,
so \cite[Corollary~6.6]{VGG} gives $\gcd(a,b)\ge16$.

For $k>1$, Proposition~\ref{prop:tilted} gives the
$(1,k)$-leading forms $cL^b,c'L^a$ in $x,y$ for some positive
integer $a$. The terms of smaller weight have $y$-degrees
strictly less than $b,a$, respectively. Thus the leading
coefficients in $y$ are nonzero constants. The weighted degrees
alone would give a common factor $k$. Lemma~\ref{lem:depress}
allows us to apply the bound to the heights $a,b$ themselves,
giving $\gcd(a,b)\ge16$.

In both cases put $d=\gcd(a,b)$ and $r=b/d$. The reduction has
stopped, so $b\nmid a$. Hence $r\ge2$ and $b=rd\ge32$.

For $k=1$, with $e$ as in \eqref{eq:maxorder},
Lemma~\ref{lem:count} and Theorem~\ref{thm:ordinary} give
\begin{equation}\label{eq:quant}
 I_1(f)\ge (r-1)e-1
          \ge (r-1)(\fl{d/2}+1)-1.
\end{equation}
This is at least eight. Since the integer $(r-1)e$ exceeds $b/4$,
it also gives $I_1(f)\ge\fl{b/4}$. For $k>1$,
Proposition~\ref{prop:tilted} gives
\begin{equation}\label{eq:quantk}
 I_k(f)\ge b-d-1=(r-1)d-1\ge15.
\end{equation}
As $d\le b/2$, the other claimed bound follows. If $k\nmid s$,
one may add one to the lower bound $b-d-1$.
\end{proof}

\Needspace{12\baselineskip}
\begin{cor}[Position and size of the first occupied layer]\label{cor:position}
Suppose that $(f,g)$ is a counterexample with $N(f)=\Delta_m$,
where $m=\deg f$. Let $s=\max\{j<m:f_j\ne0\}$. Then
\[
             s\ge\cl{m/2}+2,\qquad I_1(f)\ge\fl{m/4}.
\]
The first inequality holds even without the hypothesis $N(f)=\Delta_m$.
\end{cor}
\begin{proof}
Keep $f$ fixed and reduce its mate by ordinary degree as in
Section~\ref{sec:class}. The resulting pair $(f,h)$ is still a
counterexample, so $m,\deg h>1$ by Lemma~\ref{lem:mate}.
By \eqref{eq:reduced}, $m\nmid\deg h$. Thus
$d_*=\gcd(m,\deg h)$ is a proper divisor of $m$, and
$d_*\le\fl{m/2}$. Apply Theorem~\ref{thm:extremal} to $(f,h)$.
Equality $\ell_f=d_*-1$ would make $(f,h)$ an automorphism.
Consequently
\[
          m-s=\ell_f\le d_*-2,\qquad
          s\ge m-d_*+2\ge\cl{m/2}+2.
\]
This argument uses only ordinary degrees. When
$N(f)=\Delta_m$, the first occupied layer below the edge is
precisely $f_s$. Theorem~\ref{thm:interior} with $k=1$ and $b=m$
gives at least $\fl{m/4}$ mixed monomials in $f_s$.
\end{proof}

\begin{cor}[A test in either component]\label{cor:test}
Suppose one component has polygon $T_{k,b}$ with $b\ge2$.
The pair is an automorphism if the first layer of that component
has at most seven occupied interior points for $k=1$, or at most
fourteen for $k>1$. The same tests apply to the total number of
occupied interior points of that component.
\end{cor}
\begin{proof}
For a counterexample, Theorem~\ref{thm:interior} gives $b\ge32$.
The first layer alone would therefore contain at least eight or
fifteen occupied interior points, respectively.
\end{proof}

\Needspace{8\baselineskip}
\begin{cor}[An estimate in the given degrees]\label{cor:given}
Let $(f,g)$ be a Jacobian pair with $1<m=\deg f<n=\deg g$
and $N(g)=\Delta_n$. Let $u$ be
the largest index below $n$ with $g_u\ne0$ and $d=\gcd(m,n)$.
Then
\[
 \#\Supp(g_u)\ge
 (n/d-1)(\fl{d/2}+1)+1
 \ \ge\ \fl{(n-m)/2}+2 .
\]
If $g_n$ has only one distinct linear factor, then
$\#\Supp(g_u)\ge n-d+1$.
\end{cor}
\begin{proof}
Apply Theorem~\ref{thm:ordinary} to $g$ with its given mate $f$.
The largest multiplicity $e$ in the common degree-$d$ form
is at least $\fl{d/2}+1$ by the two-factor theorem.
Neither axis divides $g_n$, so Lemma~\ref{lem:count} gives
$\#\Supp(g_u)\ge(n/d-1)e+1$. Now
\[
 (n/d-1)(\fl{d/2}+1)>(n-d)/2\ge(n-m)/2 .
\]
Taking integer parts proves the second inequality. In the
single-factor case take $e=d$.
\end{proof}

\begin{example}[Sharpness of the gap bounds]\label{ex:sharp}
Let $d,r\ge2$, $b=rd$ and $q=b-d$. First put $L=x+y$,
$B=x-qy$ and
\[
                      g=L^d+B,\qquad f=g^r+L .
\]
These are coordinates since $L=f-g^r$, $B=g-L^d$ and
$J(L,B)=-(q+1)\ne0$. We have $\deg f=b$, $\deg g=d$ and
$\gcd(b,d)=d$. In the expansion of $(L^d+B)^r$, each replacement
of $L^d$ by $B$ lowers the degree by $d-1$. The added $L$ has
degree one. Therefore the first layer is
\[
 f_{q+1}=r(x+y)^q(x-qy),\qquad \ell=b-(q+1)=d-1 .
\]
Here $g$ also has gap $d-1$. The normal form of
Theorem~\ref{thm:extremal} is visible with $(X,Y)=(L,B)$,
$U=g$ and $V=f$. On $L=0$ the restriction of $f$ is $B^r$, of
degree $r$ as asserted in Theorem~\ref{thm:ordinary}. For example,
with $d=3$ and $r=2$ the occupied degrees of the pair include
$2,3,4$. The equality $2+4=3+3$ violates the hypothesis of
\cite[(1.1)]{Lee}, although both gaps are extremal.

The coefficient of $x^{q+1-i}y^i$ in $f_{q+1}$, divided by $r$,
equals $\binom qi-q\binom q{i-1}$ with out-of-range binomial
coefficients zero. For $1\le i\le q$ it vanishes precisely when
$(q+1-i)/i=q$, that is, when $i=1$. Both pure terms occur.
Thus the layer has $q+1$ terms and $q-1$ occupied interior points,
attaining the single-factor count in Corollary~\ref{cor:given}
after interchanging the components.

For $k>1$ put $L=y+x^k$, $g=L^d+x$ and $f=g^r+L$. Again these
are coordinates, since $L=f-g^r$ and $x=g-L^d$. In the coordinates
$(L,x)$ both polynomials are nonlinear. Their leading forms in
the original $(1,k)$-grading are $L^b,L^d$. The next term of $f$
is obtained by taking one copy of $x$ in the expansion of $g^r$.
It has weight $kq+1>k$, so the added $L$ does not affect it. Thus
\[
       f_{[kq+1]}=rxL^q,\qquad \ell=kb-(kq+1)=kd-1 .
\]
Here $f(x,-x^k)=x^r$. The layer contains exactly $q$ mixed terms
and one pure term, attaining the improved count for $k\nmid s$.
These examples establish sharpness for the gap and single-factor
estimates on Jacobian pairs. They give no sharpness assertion for
the numerical thresholds in Theorem~\ref{thm:interior}.
\end{example}

\Needspace{13\baselineskip}
\subsection{Counting with two prescribed factors}\label{sec:twozeros}
In the standard triangle, \eqref{eq:quant} uses only the larger
multiplicity. We now use both multiplicities in the given
coordinates. The next auxiliary result identifies the ratios at
which the two sets of vanishing conditions may become dependent.

\begin{prop}[Two prescribed roots]\label{prop:twozeros}
Fix positive integers $s,A,B$ with $M=A+B\le s$.
There is a finite set $E_{s,A,B}\subset\cs\setminus\{1\}$ of
algebraic numbers, containing no positive real number, with the
following property. Let $U$ be a nonzero homogeneous binary form
of degree $s$. Suppose that $U(1,z)$ has distinct nonzero roots
$\alpha,\beta$ of multiplicities at least $A,B$, respectively.
Then
\[
       \beta/\alpha\notin E_{s,A,B}
       \quad\Longrightarrow\quad \#\Supp(U)\ge A+B+1 .
\]
\end{prop}
\begin{proof}
The polynomial $W(z)=U(1,\alpha z)$ has the same number of
terms as $U$ by homogeneity, and its prescribed roots are $1$
and $\xi=\beta/\alpha$. For each
$S=\{j_1<\cdots<j_M\}\subseteq\{0,\ldots,s\}$ let $D_S(u)$ be the
determinant with columns in increasing order of $j$ and rows
\[
        (j^i)_{j\in S}\quad(0\le i<A),\qquad
        (j^i u^j)_{j\in S}\quad(0\le i<B),
\]
in this order, with $j^0=1$. These rows evaluate $(z\,d/dz)^i$
at $1$ and $u$. At a nonzero node the resulting vanishing
conditions are equivalent to the ordinary derivative conditions,
since the change of operators is triangular with diagonal $z^i$.

If $u>0$ and $u\ne1$, a singular matrix would have a nonzero
\emph{real} kernel vector. It would give a real polynomial
with at most $M$ nonzero terms and at least $M$ positive roots
counted with multiplicity, contrary to Descartes' rule of signs.
Thus each $D_S$ is a nonzero polynomial in $\Z[u]$. Define
\[
       E_{s,A,B}=\bigcup_S
       \{u\in\cs\setminus\{1\}:D_S(u)=0\}.
\]
This finite union has all the stated properties. If $W$ has
at most $M$ terms, enlarge its exponent set to such an $S$ and
pad its coefficient vector with zeros. The vector lies in the
kernel at $u=\xi$ and is nonzero. Hence $\xi\in E_{s,A,B}$.
\end{proof}

\smallskip
\noindent\emph{Relation to generalized confluent Vandermonde
determinants.}
For $S$ as above put $\lambda_i=j_{M+1-i}-(M-i)$, $1\le i\le M$.
This is a partition. Write $s_\lambda$ for the Schur polynomial
and $1^{[A]},u^{[B]}$ for a list of $A$ ones and $B$ copies of $u$.
The bialternant formula of Gonz\'alez-Serrano and Maximenko
\cite[Theorem~1.1 and Definition~4.1 of the preprint]{GSM} gives
\[
 D_S(u)=
 \left(\prod_{i=0}^{A-1}i!\right)
 \left(\prod_{i=0}^{B-1}i!\right)
 u^{\binom{B}{2}}(u-1)^{AB}\,
 s_\lambda(1^{[A]},u^{[B]}).
\]
Indeed, at a node $v$ the triangular change from the normalized
derivatives $(d/dz)^i/i!$ to $(z\,d/dz)^i$ has diagonal entries
$i!v^i$. For increasing exponents $0,\ldots,M-1$ the normalized
confluent Vandermonde determinant is $(u-1)^{AB}$. Reversing the
exponent order in both determinants of the quotient preserves
their ratio.

For general binary forms the exception is necessary even for
ratios which are not roots of unity. Indeed
\[
             (y-x)^2(y+2x)=y^3-3x^2y+2x^3
\]
has only three terms for $A=2$, $B=1$ and $\xi=-2$.

\Needspace{16\baselineskip}
\begin{cor}[The first layer in a standard triangle]\label{cor:prescribed}
Suppose $(f,g)$ is a counterexample with $N(f)=\Delta_m$.
Keep $f$ fixed and reduce its mate to $h$ by ordinary degree as
in Section~\ref{sec:class}. Set $d=\gcd(m,\deg h)$, $r=m/d$ and
write $f_m=cH^r$ with $\deg H=d$. Let $s$ be the next occupied
degree of $f$. Each of the following conditions implies
\[
                I_1(f)\ge m-d-1\ge\cl{m/2}-1\ge15 .
\]
\begin{enumerate}
\item $H$ has a single distinct linear factor.
\item $H(1,z)$ has distinct roots $\alpha,\beta$ of multiplicities
$a,b$ with $\beta/\alpha\notin E_{s,(r-1)a,(r-1)b}$.
\end{enumerate}
\end{cor}
\begin{proof}
As in the proof of Theorem~\ref{thm:interior}, $r\ge2$ and
$d\ge16$. Both pure powers occur in $f_m$, so neither $x$ nor
$y$ divides $H$. In (i), take $e=d$ in \eqref{eq:quant}.
In (ii), $a+b=d$ and Theorem~\ref{thm:ordinary} applied to $(f,h)$
gives $H^{r-1}\mid f_s$. Thus $s\ge(r-1)d$ and
Proposition~\ref{prop:twozeros} gives
$\#\Supp(f_s)\ge(r-1)d+1$. At most two terms are pure, whence
$I_1(f)\ge(r-1)d-1=m-d-1$. The remaining inequalities follow
from $d\le m/2$ and $m\ge32$.
\end{proof}

For fixed $m$ one may use the finite union of all $E_{s,A,B}$
with $1\le s<m$ and $A,B\ge1$, $A+B\le s$. This larger exceptional
set depends only on $m$ and is still disjoint from the positive
real axis. The two roots in (ii) are also the two roots of
$f_m(1,z)$, so this version is independent of the reduced mate.

\Needspace{14\baselineskip}
\section{What the coefficients determine}\label{sec:spectrum}

The boundary hypotheses of Theorems~\ref{thm:both}
and~\ref{thm:main} are sufficient for invertibility.
To see how much freedom remains without these restrictions, we
now fix the supports and ask which linear combinations can lower
the degree. We start with the rank criterion for a given pair.

\begin{prop}\label{prop:rank}
Let $(f,g)$ be a Jacobian pair with $D=\max(\deg f,\deg g)>1$. For $j=0,\ldots,D$ let $M_j$
be the matrix whose rows are the coefficient pairs $(f_{uv},g_{uv})$
of $x^uy^v$ for $u+v>j$, omitting zero rows. Then
\[
         \min\SpecD(f,g)=\min\{j:\operatorname{rank} M_j<2\}.
\]
There is exactly one projective direction $[\lambda:\mu]$ giving
degree less than $D$. If its degree is $r$, then
$\SpecD(f,g)=\{r,D\}$. In particular $1\in\SpecD(f,g)$ in
Proposition~\ref{prop:linear} is equivalent to
$\operatorname{rank} M_1=1$.
\end{prop}
\begin{proof}
A combination has degree at most $j$ exactly when its coefficient
column is in the kernel of $M_j$. The matrix $M_0$ has rank two
by the Jacobian condition at the origin. The matrix $M_{D-1}$ has
rank one, trivially for unequal degrees and by
Lemma~\ref{lem:power} for equal degrees. Its kernel gives the
unique direction. For $1\le j<D$ the rank is at least one.
\end{proof}

\subsection{Prescribing the occupied layers}
Let $D\ge2$, choose $S\subseteq\{2,\dots,D\}$ with $D\in S$,
and take $c_j\in\cs$ for $j\in S$. Set
\[
 L=2x-y,\quad P(T)=\sum_{j\in S}c_jT^j,\qquad
 (f,g)=(x+P(L),\ y+2P(L)).
\]
Then $2f-g=L$ and $J(f,g)=1$. Both polygons are $\Delta_D$,
and each polynomial has exactly
\[
                        \sum_{j\in S,\ j<D}(j-1)
\]
occupied interior points. Indeed, each selected power contributes
every term on its degree line. The inverse at $(U,V)$ is
\[
                 (U-P(2U-V),\ V-2P(2U-V)).
\]
Geometrically each line $L=t$ is translated by $P(t)(1,2)$.
As $S$ varies, every interior count between zero and
$(D-1)(D-2)/2$ occurs. The possible contributions are the subset
sums of $1,\ldots,D-2$, which fill this interval by induction.
In particular the choice $S=\{2,\ldots,D\}$ recovers the
construction with all interior points occupied.

\subsection{Fixing all the supports}
\begin{proof}[Proof of Theorem~\ref{thm:fixed}]
For necessity, cancel the degree-$D$ terms in the unique direction
of Proposition~\ref{prop:rank}. Complete that row to an invertible
target matrix. The second row lies outside the cancelling direction,
so the transformed automorphism has degrees $(r,D)$ with $r<D$.
The degree divisibility theorem for plane automorphisms
\cite{vdK} gives $r\mid D$ (see also \cite[formula~(3) of the
preprint]{Karas}).

Conversely, fix $r\mid D$, $1\le r<D$, and put $q=D/r$. Define
\[
 A=x+y,\qquad B=x+2y,\qquad
 P_j(T)=\sum_{i=2}^j T^i\quad(P_1=0).
\]
Use the two shears
\begin{equation}\label{eq:family}
 u=A+P_r(B),\qquad v=B+P_q(u),\qquad
                   f_r=u+v,\quad g_r=v.
\end{equation}
Each step has determinant one, including the initial change to
$A,B$. The inverse is given successively by
\[
 u=U-V,\quad B=V-P_q(u),\quad A=u-P_r(B),\quad
 x=2A-B,\quad y=B-A.
\]
The linear parts of the output are $A+B$ and $B$ for every $r$.

Every degree from $1$ through $r$ occurs in $u$, with all monomials
of that degree having positive coefficients. In $u^j$ the degrees
are precisely $j,\ldots,jr$. In fact every integer in this interval
is a sum of $j$ integers from $1$ to $r$, and the product of full
positive homogeneous forms has every coefficient positive.
For $r=1$ the intervals $[j,jr]$, $2\le j\le q$, are the
successive singletons from $2$ to $D$. For $r\ge2$ consecutive
intervals overlap since $jr\ge j+1$. They therefore cover every
integer from $2$ to $qr=D$. All coefficients involved are
positive, so neither $v$ nor $u+v$ loses a monomial. Together with
the linear parts this proves the assertion on the supports.

Finally,
\[
       \lambda f_r+\mu g_r=\lambda u+(\lambda+\mu)v.
\]
The degrees of $u,v$ are $r,D$. The degree drops exactly when
$\lambda+\mu=0$, and then it is $r$.
\end{proof}

\begin{example}[The quartic pair and its extensions]
For $D=4$ the choices $r=1,2$ give respectively
\[
 (A+B+P_4(A),\ B+P_4(A)),\qquad
 (u+v,v),\quad u=A+B^2,\quad v=B+u^2.
\]
Under the first map the lines $U-V=t$ pull back to $A=t$.
Under the second they pull back to the parabolas $A=t-B^2$.
In general their inverse images in \eqref{eq:family} are the
graphs $A=t-P_r(B)$ of degree $r$. Only $r=1$ gives a family
of lines. When $D=12$ the smaller degrees are $1,2,3,4,6$.
For all four choices $r>1$ both leading forms equal $B^{12}$. The different degrees are detected below the
top edge.
\end{example}

\Needspace{14\baselineskip}
\subsection*{Further questions}
Theorem~\ref{thm:main} settles the triangular case of the
following question. If a polynomial $f$ admits a Jacobian mate
and $\Supp(f)\subseteq\partial N(f)$, must $f$ be a coordinate?
The proof of Theorem~\ref{thm:both} explains where the second
support enters. At an edge of negative slope,
Lemma~\ref{lem:generalface} forces multiplicity two on the $f$ side.
The comparison of multiplicities requires the same conclusion
for $g$. In the other case, the degree bound for $R$ in
\eqref{eq:axislast} uses the restrictions on both $G_1$ and $G_2$.

The exceptional ratios in Corollary~\ref{cor:prescribed} leave
a second question. For general binary forms the determinant in
Proposition~\ref{prop:twozeros} can vanish. Can the Jacobian
condition nevertheless force $I_1(f)\ge\cl{m/2}-1$ for every
component with $N(f)=\Delta_m$ of a hypothetical counterexample,
including at these ratios?


\Needspace{35\baselineskip}

\end{document}